\documentclass[11pt]{article}

\usepackage[letterpaper,margin=1.1in]{geometry}
\usepackage{amsmath,amssymb,amsthm,mathtools}
\usepackage{graphicx}
\usepackage{booktabs,tabularx,array}
\usepackage{enumitem}
\usepackage{url}
\usepackage[hidelinks]{hyperref}
\usepackage{microtype}
\usepackage{multicol}
\usepackage{amsfonts}
\usepackage{epsfig}
\usepackage{color}
\usepackage[all]{xy}
\usepackage{multicol}
\usepackage{vcell}
\usepackage{array,multirow}

\allowdisplaybreaks
\newcolumntype{Y}{>{\raggedright\arraybackslash}X}

\newtheorem{theorem}{Theorem}[section]
\newtheorem{proposition}{Proposition}[section]
\newtheorem{remark}[proposition]{Remark}
\newtheorem{remarks}[proposition]{Remarks}
\newtheorem{Example}[proposition]{Example}

\newcommand{\R}{\mathbb{R}}
\newcommand{\SigM}{\Sigma^{M}}

\title{The Circles of a Space Curve, Their Contact and Their Centres}

\author{
Fawaz Alharbi\\
Department of Mathematics, Faculty of Sciences, Umm Al-Qura University,\\
Makkah, Saudi Arabia\\
\texttt{fdlohaibi@uqu.edu.sa}
\and
Graham Reeve\\
Liverpool Hope University,\\
Liverpool, United Kingdom\\
\texttt{reeveg@hope.ac.uk}
}

\date{}

\begin{document}

\maketitle

\begin{abstract}
In this article, we investigate the contact between circles and regular
space curves in Euclidean 3-space. This contact gives rise to an
associated surface $\SigM$, formed by the centres of circles having higher
order contact with the curve. We classify the relevant singularities of the
contact map and give a geometric interpretation of the contact
types in terms of circular sections of the
osculating sphere.  We then study the contact relates to the geometry and singularities of the surface $\SigM$,
including cuspidal edges, Whitney umbrellas and folded
umbrellas. We determine how these surface singularities relate to the
contact types $X_{2,4}$, $X_{2,5}$, $X_{3,4}$ and $X_{3,5}$.
\end{abstract}

\medskip


\medskip


\section{Introduction}
The contact between space curves and model submanifolds,
such as lines, planes and spheres, has been studied
extensively using methods from singularity theory.
Such contact can be described through the singularities
of associated families of functions or mappings.
For example, contact with lines is studied through
orthogonal projections onto planes, whilst contact
with planes is described by height functions, whose
singularities detect points of vanishing torsion.
The contact of space curves with spheres is studied
through families of distance-squared functions,
which describe osculating spheres and their
higher-order contact with the curve.
For an overview of these constructions and their
singularities, see \cite{IFRT}, and for further
information on contact with spheres see \cite{BruGib,UV}.

The contact between circles and surfaces in 3-space
has also been studied, notably in
\cite{Diatta, GRUV,Montaldi,CirSur}.
For space curves, however, the study of contact
with circles has largely concentrated only on osculating
circles, that is, the circle given by the intersection between the osculating plane and the osculating sphere 
(see, for example,
\cite{forgotten,osc_circles_sing,osc_circles}). We are not aware of a systematic study of the contact between space curves and the more general family of tangent circles.
Unlike the osculating circle, which is uniquely determined at each point of a space curve, there is a two-parameter family of circles tangent to the curve. We investigate how the contact changes within this family and how the resulting contact conditions determine the geometry of a certain locus of circle centres, which we call the Meusnier surface and denote by $\Sigma^M$.

In the present article we study contact with circles
following \cite{CirSur}, where contact between circles
and surfaces was studied, but here we extend this to
space curves. This is done by means of a contact map
from $\mathbb{R}$ to $\mathbb{R}^2$. We first classify
the singularities of this map, which are the
singularities $X_{i,j}$ in the sense of Goryunov
\cite{Gory}.

The resulting classification has a natural geometric
interpretation. At a point of non-vanishing torsion,
ordinary tangency is generically of type $X_{2,3}$,
whilst circles having at least $X_{2,4}$ contact are
precisely the non-degenerate circular sections of the
osculating sphere by planes containing the tangent
line to the curve. The contact is generically of type
$X_{2,4}$, becoming $X_{2,5}$ when the osculating
sphere has higher-order contact with the space curve (over-osculating).
$X_{34}$ contact occurs when the circle is the intersection between the osculating plane and the osculating sphere (i.e. what some authors call the osculating circle \cite{forgotten}), and $X_{35}$ when the plane is osculating but the sphere is over-osculating. 

The locus of centres of circles having at least
$X_{2,4}$ contact at a fixed point of the space curve
is itself a circle in the normal plane, whose diameter
joins the point on the curve to the centre of its
osculating sphere. We call this the Meusnier circle.
As the point varies along the space curve, these
circles sweep out the Meusnier surface $\Sigma^M$.

This surface $\Sigma^M$ is in some sense an analogue of the
evolute of a plane curve, which is the locus of centres
of circles with at least $A_2$ contact. When the
definition of the evolute (sometimes called the focal
curve) is extended to space curves in $\mathbb{R}^3$,
it is taken to be the locus of centres of spheres with
at least $A_3$ contact. Here, however, we retain circles
as the model submanifolds and take the centres of circles with at least $X_{2,4}$ contact to be the surface of interest. 

We then investigate how the singularities of the
contact map relate to the singularities of the surface
$\Sigma^M$. We determine the singularity types of
$\Sigma^M$ up to diffeomorphism by parametrising the
surface and studying it up to $\mathcal{A}$-equivalence.
We find that Whitney umbrella (cross-cap) singularities
occur at distinguished points of the $X_{2,5}$ locus.
The centres of the osculating circles generically trace
out a cuspidal edge of $\Sigma^M$, and at special points
along this edge the surface develops a folded umbrella
singularity (cuspidal cross-cap).

In Section \ref{sec:contact-map}  the contact map is introduced.   In Section \ref{sec:singularities} we obtain the geometric criteria for the singularities of the map.  In Section \ref{subsec:geometry-contact-loci} we introduce the surface $\Sigma^M$ and see how it is a {\em circular surface} \cite{circularsurface} (but with varying radius) with a smooth base space curve, denoted $c(t)$.  In Section 4 we then classify the singularities and study the geometry of the surface $\Sigma^M$ and relate this back to the local geometry of the curve $\gamma$ and the singularities of the contact map.  This section includes some examples of space curves and pictures of  their local associated surfaces $\Sigma^M$. In Section 5 we give some concluding remarks.  

\section{The contact map}\label{sec:contact-map}
Consider a generic regular space curve $\gamma:I\to\R^3$, parametrised by arc length.
Fix a point $\gamma(t_0)$ at which $\kappa(t_0)\neq 0$. After translating the
parameter, we may assume that $t_0=0$. We translate and rotate the ambient
coordinates so that
\[
\gamma(0)=0,\qquad
T(0)=(1,0,0),\qquad
N(0)=(0,1,0),\qquad
B(0)=(0,0,1).
\]
Thus the osculating plane of $\gamma$ at the origin is the $xy$-plane. Using the
standard Frenet-Serret frame expansion (\cite{BruGib, doCarmo}), we write
$\gamma(t)=(x(t),y(t),z(t))$, where
\begin{align*}
x(t)&=t-\frac{\kappa^2}{6}t^3-\frac{\kappa\kappa'}{8}t^4
+\frac{\kappa^4+\kappa^2\tau^2-3(\kappa')^2-4\kappa\kappa''}{120}t^5+\cdots,\\
y(t)&=\frac{\kappa}{2}t^2+\frac{\kappa'}{6}t^3
+\frac{\kappa''-\kappa^3-\kappa\tau^2}{24}t^4
+\frac{\kappa'''-6\kappa^2\kappa'-3\kappa'\tau^2-3\kappa\tau\tau'}{120}t^5+\cdots,\\
z(t)&=\frac{\kappa\tau}{6}t^3+\frac{2\kappa'\tau+\kappa\tau'}{24}t^4
+\frac{-\kappa^3\tau-\kappa\tau^3+3\kappa''\tau+3\kappa'\tau'
+\kappa\tau''}{120}t^5+\cdots.
\end{align*}
Here $\kappa$ and $\tau$ and their various derivatives with respect to $t$ (signified by the primes) are all constants and denote the curvature and torsion (and their various derivatives) for the curve $\gamma$ at the origin, $t=0$, and the ellipsis ``..." stands for terms in $t$ of order higher than 5.%, but note that in order to check the conditions in Proposition \ref{prop-folded} we actually need to include the jet up to degree 8 (!).

\medskip

Following the approach of \cite{CirSur}, we introduce the \emph{circle map}
$G:\R^3\to\R^2$ defined by
\begin{align*}
G:(x,y,z)&\longmapsto (G_1,G_2),\\
G_1&=a(x-u)+b(y-v)+(z-w),\\
G_2&=(x-u)^2+(y-v)^2+(z-w)^2-\rho,
\end{align*}
with parameters $(a,b,u,v,w,\rho)\in\R^6$. For $\rho>0$, the zero set
$G^{-1}(0,0)$ is the circle obtained as the intersection of the plane
$G_1 =0$
which has normal vector $(a,b,1)$ and contains the point $(u,v,w)$, with
the sphere centred at $(u,v,w)$ and having radius $\sqrt{\rho}$. 

\medskip

The contact between $\gamma$ and a circle from this family is encoded by
restricting $G$ to the curve. Thus we define the contact map
\begin{equation*}
\Psi:\R\to\R^2,\qquad
\Psi(t)=(X(t),Y(t))
=\bigl(G_1(x(t),y(t),z(t)),G_2(x(t),y(t),z(t))\bigr).
\end{equation*}
The condition $\Psi(0)=0$ expresses incidence of the circle with the curve at
the chosen base point, while the higher-order behaviour of $\Psi$ records the
order and type of contact (see, for example, Montaldi \cite{Montaldi}). Since
$\gamma(0)=0$, the incidence condition is equivalent to
\[
w=-au-bv,\qquad
\rho=u^2+v^2+w^2.
\]

Substituting the above Taylor expansions of $\gamma$ into $G$ gives
\begin{align*}
X(t)&=
a\left(t-\frac{1}{6}\kappa^2t^3+\cdots\right)
+b\left(\frac12\kappa t^2+\frac16\kappa't^3+\cdots\right)
+\frac16\kappa\tau t^3+\cdots-au-bv-w,\\
Y(t)&=
\left(t-\frac16\kappa^2t^3+\cdots-u\right)^2
+\left(\frac12\kappa t^2+\frac16\kappa't^3+\cdots-v\right)^2\\
&\qquad
+\left(\frac16\kappa\tau t^3+\cdots-w\right)^2-\rho
\end{align*}
where \(a,b,u,v,w,\rho\) are the parameters describing the family of circles,
whereas $\kappa,\kappa',\tau$ and the higher derivatives of the Frenet-Serret
invariants are fixed by the jet of $\gamma$ at $t=0$, and ``..." stands for terms in $t$ of order higher than 3.

\begin{figure}[htbp]
\centering
\includegraphics[width=0.4\textwidth]{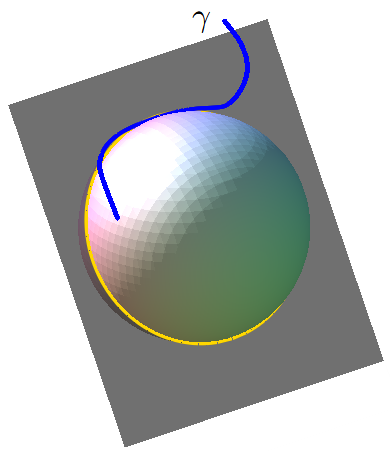}
\caption{The curve $\gamma(t)$ (blue) together with the sphere and the plane whose
intersection gives one of the contact circles (yellow).}
\label{fig:grh1}
\end{figure}

\section{Singularities of type $X_{i,j}$}\label{sec:singularities}

The contact between a space curve and circles can be studied by classifying
the singularities of the map $\Psi$ up to contact equivalence. For contact between
circles and curves in the plane, the usual contact map is from $\R$ to $\R$, and the
contact is measured in terms of \emph{point contact} 
or in terms of $A_k$ singularities of the map (see, for example, \cite{Arno, BruGib, IFRT, Porteous}).
However, in the present setting, the contact map is from $\R$ to $\R^2$, so it does
not make sense to describe the contact solely in terms of point contact. Instead,
we use the singularities of the map itself, which in our setting are the
$X_{i,j}$ singularities of Goryunov \cite{Gory}.

\subsection{Conditions for $X_{i,j}$}

Let $\Psi(t)=(X(t),Y(t))$ be a smooth map-germ with $\Psi(0)=0$, and set
\[
\psi_k:=\Psi^{(k)}(0)\in\R^2,\qquad k\geq1.
\]
Suppose that $\psi_1=0$. Let $i$ and $j$ be integers with $i<j$, determined
by the conditions
\[
\psi_1=\cdots=\psi_{i-1}=0,\qquad \psi_i\neq0,
\]
and
\[
\det(\psi_i,\psi_k)=0
\quad\text{for }i\leq k<j,
\qquad
\det(\psi_i,\psi_j)\neq0.
\]
Thus, $i$ is the first order for which the jet of $\Psi$ is nonzero, while
$j$ is the first order for which
\[
\operatorname{span}\{\psi_i,\ldots,\psi_j\}
\]
is two-dimensional. In this case we say that $\Psi$ has type $X_{i,j}$ at the
origin. Its lowest-order representative is $(t^i,t^j)$, up to a change of
coordinates in the target and a reparametrisation of the source.

\subsection{Classification of contact types}
%\subsection{Recognition of $X_{i,j}$-contact}

For the contact map $\Psi$ defined in Section~\ref{sec:contact-map}, we have
$\psi_1=(a,-2u)$. Hence, a singular point of $\Psi$ satisfies $a=u=0$.
Then, the incidence conditions give
$w=-bv$ and $\rho=v^2+w^2=(1+b^2)v^2$. On this singular locus, the next
derivatives are
\begin{align*}
\psi_2&=
\bigl(b\kappa,\,2-2\kappa v\bigr),\\
\psi_3&=
\bigl(b\kappa'+\kappa\tau,\,
2v(b\kappa\tau-\kappa')\bigr),\\
\psi_4&=
\Bigl(
b(-\kappa^3-\kappa\tau^2+\kappa'')
+2\kappa'\tau+\kappa\tau',\\
&\qquad
-2\kappa^2
-2v(-\kappa^3-\kappa\tau^2+\kappa'')
+2bv(2\kappa'\tau+\kappa\tau')
\Bigr),\\
\psi_5&=
\Bigl(
b(-6\kappa'\kappa^2-3\kappa'\tau^2-3\kappa\tau\tau'
+\kappa''')\\
&\qquad
-\kappa^3\tau-\kappa\tau^3+3\kappa''\tau
+3\kappa'\tau'+\kappa\tau'',\\
&\qquad
-10\kappa\kappa'
-2v(-6\kappa'\kappa^2-3\kappa'\tau^2-3\kappa\tau\tau'
+\kappa''')\\
&\qquad
+2bv(-\kappa^3\tau-\kappa\tau^3+3\kappa''\tau
+3\kappa'\tau'+\kappa\tau'')
\Bigr).
\end{align*}

\noindent {\bf{  $X_{2,j}$ Strata} }\\

First, we consider the case $\psi_2\neq0$, which is equivalent to
$b\neq0$ or $v\neq1/\kappa$. The first determinant required to distinguish
the corresponding $X_{2,j}$ contact types is
$$
\det(\psi_2,\psi_3)
=
2\left(
(b^2+1)\kappa^2\tau v-b\kappa'-\kappa\tau
\right).
$$
If this determinant is nonzero then the contact is of type $X_{2,3}$.
For the higher $X_{2,j}$ types, we distinguish the following two cases.

\medskip

\noindent
{\bf Case 1:} When $\tau\neq0$, the condition
$\det(\psi_2,\psi_3)=0$ is equivalent to
\begin{equation}\label{eq:X24-v}
v=
\frac{b\kappa'+\kappa\tau}
{\tau(b^2+1)\kappa^2}.
\end{equation}
If $b=0$ then \eqref{eq:X24-v} gives $v=1/\kappa$,
and hence $\psi_2=0$. Therefore, in the case
$\psi_2\neq0$, we must have $b\neq0$.

Substitution of \eqref{eq:X24-v} gives
\begin{equation}
\det(\psi_2,\psi_4)
=
\frac{2b}{\kappa\tau}
\Bigl(
\kappa^2\tau^3
-\kappa\kappa''\tau
+2\kappa^{\prime\mkern2mu 2}\tau
+\kappa\kappa'\tau'
\Bigr).
\label{eq:det24}
\end{equation}

The expression in brackets is closely related to
the invariant $\sigma$  (see Remark \ref{sigma remarks}) given by

\begin{equation}
\label{sigma-exp}
\sigma:=
\frac{\tau}{\kappa}
+\left(\frac{(1/\kappa)'}{\tau}\right)'.
\end{equation}

Indeed,
\[
\kappa^2\tau^3-\kappa\kappa''\tau
+2{\kappa'}^2\tau+\kappa\kappa'\tau'
=
\kappa^3\tau^2\sigma.
\]

Thus,
\[
\det(\psi_2,\psi_4)=2b\kappa^2\tau\sigma.
\]
Since $b\neq0$ and $\tau\neq0$, the contact is
of type $X_{2,4}$ when $\sigma\neq0$.

If $\sigma=0$, we consider the next determinant,
\begin{equation}
\det(\psi_2,\psi_5)
=
\frac{2b}{\kappa\tau}
\frac{d}{dt}\bigl(\kappa^3\tau^2\sigma\bigr).
\label{eq:det25}
\end{equation}
Since $\sigma=0$, this reduces to
\[
\det(\psi_2,\psi_5)
=
2b\kappa^2\tau\sigma'.
\]
Hence, the contact is of type $X_{2,5}$
when $\sigma=0$ and $\sigma'\neq0$.

\medskip
\noindent
{\bf Case 2:} When $\tau=0$, the first determinant
reduces to
\[
\det(\psi_2,\psi_3)=-2b\kappa'.
\]
At a generic zero of torsion, $\tau'\neq0$ and
$\kappa'\neq0$. Hence, if $b\neq0$, then
$\det(\psi_2,\psi_3)\neq0$ and the contact is
of type $X_{2,3}$.

If $\det(\psi_2,\psi_3)=0$, then $b=0$.
Since $\psi_2\neq0$, we have $v\neq1/\kappa$,
and
\[
\det(\psi_2,\psi_4)
=
2\kappa\tau'(\kappa v-1)\neq0.
\]
Thus, the contact is of type $X_{2,4}$.
No further degeneration is generically possible
in the $\tau=0$ case.

\medskip

\noindent {\bf{  $X_{3,j}$ Strata} }\\
Next, we consider the case $\psi_2=0$. From the expression for
$\psi_2$, this is equivalent to
$$
b=0
\qquad \mbox{and} \qquad
v=\frac{1}{\kappa}.
$$

Note that $b=0$ means the centre of the circle lies in the osculating plane to $\gamma$, and further the condition $v=\frac{1}{\kappa}$ gives the centre of the osculating circle.
Under these conditions,
$$
\psi_3=
\left(\kappa\tau,-\frac{2\kappa'}{\kappa}\right).
$$
Hence, $\psi_3\neq0$ when $(\tau,\kappa')\neq(0,0)$. The determinants
required to distinguish the corresponding $X_{3,j}$ contact types are
\begin{equation}
\det(\psi_3,\psi_4)
=
\frac{2}{\kappa}
\Bigl(
\kappa^2\tau^3
-\kappa\kappa''\tau
+2\kappa^{\prime\mkern2mu 2}\tau
+\kappa\kappa'\tau'
\Bigr)
\label{eq:det34}
\end{equation}
and
\begin{equation}
\det(\psi_3,\psi_5)
=
\frac{2}{\kappa}
\Bigl(
2\kappa\kappa'\tau^3
+3\kappa^2\tau^2\tau'
+3\kappa'\kappa''\tau
+\kappa\kappa'\tau''
+3\kappa^{\prime\mkern2mu 2}\tau'
-\kappa\tau\kappa'''
\Bigr).
\label{eq:det35}
\end{equation}

For the $X_{3,j}$ types, we again distinguish the following two cases.

\medskip

\noindent
{\bf Case 1:} When $\tau\neq0$,  from expression \eqref{eq:det34}, if
$$
\kappa^2\tau^3
-\kappa\kappa''\tau
+2\kappa^{\prime\mkern2mu 2}\tau
+\kappa\kappa'\tau'\neq0,
$$
then $\det(\psi_3,\psi_4)\neq0$, and the contact is of type $X_{3,4}$.

If however, the expression  \eqref{eq:det34} vanishes, 
we consider the next determinant. From \eqref{eq:det35}, the contact is
of type $X_{3,5}$ when

$$
2\kappa\kappa'\tau^3
+3\kappa^2\tau^2\tau'
+3\kappa'\kappa''\tau
+\kappa\kappa'\tau''
+3\kappa^{\prime\mkern2mu 2}\tau'
-\kappa\tau\kappa'''\neq0.
$$
Note that this expression vanishes precisely when $\sigma'$, the derivative of expression (\ref{sigma-exp}), does.

\medskip

\noindent
{\bf Case 2:} On the $X_{3,j}$ with $b=0$ and $v=1/\kappa$ at a generic zero of torsion, $\tau=0$, with $\tau'\neq0$ and $\kappa'\neq0$. In this case, \eqref{eq:det34} reduces to
$$
\det(\psi_3,\psi_4)
=
2\kappa'\tau'\neq0.
$$

Therefore, the contact is of type $X_{3,4}$, and $X_{3,5}$ and more degenerate cases do not occur generically at a zero of torsion.

\bigskip

Under the usual genericity assumptions, no further degenerate singularities
occur. The condition

$$
\kappa^2\tau^3
-\kappa\kappa''\tau
+2\kappa^{\prime\mkern2mu 2}\tau
+\kappa\kappa'\tau'=0
$$

may occur at isolated points of the space curve and gives rise to the
$X_{2,5}$ and $X_{3,5}$ contact types. A further degeneration would require
the additional vanishing of the expression in \eqref{eq:det25}. This imposes
a second independent condition on the jet of the space curve and is excluded
for a generic curve by the relevant transversality theorem 
\cite{BruGib}. Thus, generically, no $X_{2,6}$ or $X_{3,6}$ contact occurs.

The choice of plane equation in Section 2 excludes
circles lying in the rectifying plane of $\gamma$ (that is, the plane spanned by $T$ and $B$).
To consider these circles, we instead take
$G_1=y-v$. On the singular locus, we have
$u=v=0$, and
\[
\psi_2=(\kappa,2), \qquad
\psi_3=(\kappa',-2w\kappa\tau).
\]
Since $\kappa\neq0$, contact of type $X_{3,j}$
cannot occur. Furthermore,
\[
\det(\psi_2,\psi_3)
=-2(\kappa^2\tau w+\kappa').
\]
For $\tau\neq0$, this vanishes when
\[
w=-\frac{\kappa'}{\tau\kappa^2}.
\]
The subsequent condition for $X_{2,4}$ contact is $\sigma\neq0$ and
for $X_{2,5}$ it is 
$\sigma=0$, $\sigma'\neq0$.
At a generic zero of torsion, the contact is
of type $X_{2,3}$ since $\kappa'\neq0$.
Thus, no additional contact types arise.

\medskip

The above discussion gives the following classification of the contact types.

\begin{proposition}
For a generic space curve, the contact map $\Psi$ is either regular or,
at a singular point, has one of the types $X_{2,3},$ $X_{2,4},$ $X_{2,5},$
$X_{3,4},$ and $ X_{3,5}.$ The corresponding recognition conditions are given in
Table~\ref{tab:contact-types}. 
\end{proposition}

\begin{table}[htbp]
\centering
\caption{Recognition conditions for the contact types of the map $\Psi$.}
\label{tab:contact-types}

\footnotesize
\setlength{\tabcolsep}{5pt}
\renewcommand{\arraystretch}{1.20}

\begin{tabularx}{\textwidth}
{|>{\centering\arraybackslash}p{0.11\textwidth}|
p{0.26\textwidth}|Y|}
\hline
\textbf{Type} & \textbf{Conditions at $t=0$} &
\textbf{Geometric conditions}\\
\hline

$A_0$ (regular)
&
$\psi_1\neq0$
&
$(a,u)\neq(0,0)$.
\\
\hline

Singular locus
&
$\psi_1=0$
&
$a=0$, $u=0$.
\\
\hline

$X_{2,3}$
&
\begin{tabular}[t]{@{}l@{}}
$\psi_1=0$, $\psi_2\neq0$,\\[-2pt]
$\det(\psi_2,\psi_3)\neq0$
\end{tabular}
&
$a=u=0$, and $b\neq0$ or $v\neq1/\kappa$.

\smallskip

\emph{Case 1:} (If $\tau\neq0$), then occurs when
\(\displaystyle
v \neq
\frac{b\kappa'+\kappa\tau}
{\tau(b^2+1)\kappa^2},
\)

\smallskip
\emph{Case 2:} If
 $\tau=0$, the condition reduces to $b\neq0$.
\\
\hline

$X_{2,4}$
&
\begin{tabular}[t]{@{}l@{}}
$\psi_1=0$, $\psi_2\neq0$,\\[-2pt]
$\det(\psi_2,\psi_3)=0$,\\[-2pt]
$\det(\psi_2,\psi_4)\neq0$
\end{tabular}
&
$a=u=0$, and $b\neq0$ or $v\neq1/\kappa$.

\smallskip
\emph{Case 1:} If $\tau\neq0$,
\(\displaystyle
v=
\frac{b\kappa'+\kappa\tau}
{\tau(b^2+1)\kappa^2},
\ b\neq0
\)
and
\(\displaystyle
\sigma \neq0.
\)

\smallskip
\emph{Case 2:} 
\(\displaystyle
\tau=0, \ \tau'\neq0, \
b=0, \ v\neq\frac1\kappa,
\)
with $\kappa'\neq0$.%generically.
\\
\hline

$X_{2,5}$
&
\begin{tabular}[t]{@{}l@{}}
$\psi_1=0$, $\psi_2\neq0$,\\[-2pt]
$\det(\psi_2,\psi_3)=0$,\\[-2pt]
$\det(\psi_2,\psi_4)=0$,\\[-2pt]
$\det(\psi_2,\psi_5)\neq0$
\end{tabular}
&
$a=u=0$, and $b\neq0$ or $v\neq1/\kappa$.

\smallskip
\emph{Case 1:}   $\tau\neq0$ and
\(\displaystyle
v=
\frac{b\kappa'+\kappa\tau}
{\tau(b^2+1)\kappa^2}, \
 b\neq0,  \
\sigma=0,\)
and
\(\displaystyle
\sigma' \neq0.
\)

\smallskip
\emph{Case 2:}  $X_{2,5}$ does not occur at a generic zero of torsion.
\\
\hline

$X_{3,4}$
&
\begin{tabular}[t]{@{}l@{}}
$\psi_1=0$, $\psi_2=0$,\\[-2pt]
$\psi_3\neq0$,\\[-2pt]
$\det(\psi_3,\psi_4)\neq0$
\end{tabular}
&
$a=u=0$, $\psi_2=0$, hence
\(\displaystyle
b=0,\ v=\frac1\kappa.
\)

\smallskip
\emph{Case 1:} \(\displaystyle
\psi_3=
\left(\kappa\tau,-\frac{2\kappa'}{\kappa}\right)\neq0,
\)
and
\(\displaystyle
\sigma\neq0.
\)

\smallskip
\emph{Case 2:} At a generic zero of torsion, the contact is $X_{3,4}$.
\\
\hline

$X_{3,5}$
&
\begin{tabular}[t]{@{}l@{}}
$\psi_1=0$, $\psi_2=0$,\\[-2pt]
$\psi_3\neq0$,\\[-2pt]
$\det(\psi_3,\psi_4)=0$,\\[-2pt]
$\det(\psi_3,\psi_5)\neq0$
\end{tabular}
&
$a=u=0$, $\psi_2=0$, hence
\(\displaystyle
b=0,\ v=\frac1\kappa,
\)
with $\psi_3\neq0$.

\smallskip
\emph{Case 1:} 
\(\displaystyle
\sigma=0,
\)
and
\(\displaystyle
\sigma'\neq0.
\)

\smallskip
\emph{Case 2:}  $X_{3,5}$ does not occur at a generic zero of torsion.
\\
\hline
\end{tabularx}
\end{table}

\subsection{Geometric interpretation of the contact types}
\label{subsec:geometry-contact-loci}

The above classification has a natural geometric interpretation.
At each point of the space curve, there is a two-parameter
family of circles tangent to the curve, generically making
$X_{2,3}$ contact. The two parameters arise from the freedom
to rotate the plane of the circle about the tangent line
and to vary its radius.

For a generic point of the space curve, and for almost every
choice of the circle plane, there is a unique radius for which
the contact is of type $X_{2,4}$. Thus, the centres of circles
making at least $X_{2,4}$ contact form a one-parameter locus
in the normal plane. As we shall show in
Section~\ref{subsec:X24locus}, this locus is a circle when
$\tau\neq0$. We call it the \emph{Meusnier circle} of the
space curve at $\gamma(t)$, denoted by $M_t$ (see Remark \ref{Meusnier-name}).
As $t$ varies, these circles sweep out a circular surface
in the sense of \cite{circularsurface}, which we call the
\emph{Meusnier surface} of $\gamma$, denoted by
\[
\Sigma^M=\bigcup_{\substack{t\in I}} M_t.
\]

Each Meusnier circle $M_t$ contains a distinguished point
corresponding to the centre of the osculating
circle of $\gamma$. This centre lies in the osculating plane and
corresponds to the centres of circles with at least $X_{3,4}$ contact. As $t$ varies, these
centres trace out the curve of osculating-circle
centres.

At special points of $\gamma$, where
\begin{equation}\label{eq:special-contact}
\kappa^2\tau^3
-\kappa\kappa''\tau
+2\kappa^{\prime\mkern2mu 2}\tau
+\kappa\kappa'\tau'=0,
\end{equation}
the contact becomes more degenerate. At such a generic point, the whole Meusnier circle is made up from centres of circles having 
$X_{2,5}$ contact, except for the osculating circle (lying in the osculating plane to the curve), which has type
$X_{3,5}$, under genericity assumptions i.e. $\tau \neq 0$ and $\sigma' \neq 0$.

\begin{remark}
\label{Meusnier-name}
The name Meusnier circle is chosen by analogy with the
Meusnier sphere associated with surfaces in 3-space.
For a fixed point and a fixed direction on a surface in 3-space, the circles of at least 3-point contact all lie on a sphere,
known as the Meusnier sphere (see \cite{Porteous}).
\end{remark}

\subsection{The $X_{2,4}$ locus and the Meusnier circle}
\label{subsec:X24locus}

We now consider the locus of centres of circles making
at least $X_{2,4}$ contact with the space curve at a
fixed point $\gamma(t_0)$, that is, $M_{t_0}$.

\begin{proposition}
\label{prop:Meusnier-circle}
Suppose that $\kappa(t_0)\neq0$. The closure of the
locus of centres of circles making at least
$X_{2,4}$ contact with the space curve at
$\gamma(t_0)$ lies in the normal plane and has
the following form.

\begin{enumerate}
\item If $\tau(t_0)\neq0$, the locus is a circle
with centre
\[
\gamma(t_0)
+\frac{1}{2\kappa}N(t_0)
-\frac{\kappa'}{2\tau\kappa^2}B(t_0)
\]
and radius
\[
R_M=
\frac{\sqrt{\kappa^2\tau^2+(\kappa')^2}}
{2|\tau|\kappa^2}.
\]
In particular, the circle passes through
$\gamma(t_0)$ and the centre of the 
osculating circle.

\item If $\tau(t_0)=0$ and
$\kappa'(t_0)\tau'(t_0)\neq0$, the locus is the
principal-normal line
\[
C(v)=\gamma(t_0)+vN(t_0).
\]
This line is also the limiting position of the
circles as $\tau\to0$.
\end{enumerate}
\end{proposition}

\begin{proof}
Without loss of generality, take $t_0=0$. On the singular locus, $a=u=0$ and
$w=-bv$. For $\tau\neq0$, the condition
$\det(\psi_2,\psi_3)=0$ gives
\[
v=
\frac{b\kappa'+\kappa\tau}
{\tau(b^2+1)\kappa^2}.
\]
Hence, the centres are parametrised by
\[
(u,v,w)=
\left(
0,\,
\frac{b\kappa'+\kappa\tau}
{\tau(b^2+1)\kappa^2},\,
-\frac{b(b\kappa'+\kappa\tau)}
{\tau(b^2+1)\kappa^2}
\right).
\]
Since $u=0$, the whole locus lies in the normal plane.
Using $w=-bv$ to eliminate $b$ from the last two coordinates of the parametrisation gives
\[
v^2+w^2-\frac{v}{\kappa}
+\frac{\kappa'}{\tau\kappa^2}w=0.
\]
Completing the squares gives
\begin{equation}
\label{compsqure}
\left(v-\frac1{2\kappa}\right)^2
+
\left(w+\frac{\kappa'}{2\tau\kappa^2}\right)^2
=
\frac{\kappa^2\tau^2+(\kappa')^2}
{4\tau^2\kappa^4}.
\end{equation}
Thus, the locus is a circle in the normal plane with
the stated centre and radius.

The Meusnier circle passes through the base point
$\gamma(0)$, since $v=w=0$ satisfies
(\ref{compsqure}). This point corresponds to a
degenerate circle of radius zero and hence belongs
to the closure of the locus of centres and if $\kappa'\neq0$, this corresponds to
\[
b=-\frac{\kappa\tau}{\kappa'}.
\] If $\kappa'=0$, the base point
is obtained in the limit $|b|\to\infty$.
Here and throughout, when considering loci of centres of
contact circles, we shall include the limiting case of
a circle of radius zero.

When $b=0$, the Meusnier circle $M_0$ contains the point
\[
\gamma(0)+\frac1\kappa N(0),
\]
which is the centre of the osculating circle (see for example \cite{osc_circles}).

\medskip

Now suppose that \(\tau=0\). Then the circular locus is
replaced by a straight line. Indeed, when $\tau=0$,
the condition $\det(\psi_2,\psi_3)=0$ reduces to
\[
-2b\kappa'=0.
\]
Assuming $\kappa'\neq0$ and $\tau'\neq0$, this gives
$b=0$, while $v$ remains free. Hence, the centres
have the form
\[
C(v)=\gamma(0)+vN(0),
\]
and lie on the principal-normal line. For
$v\neq1/\kappa$, the contact is of type $X_{2,4}$,
while $v=1/\kappa$ gives the osculating circle,
with contact of type $X_{3,4}$.

This straight line is also the limiting position
of the Meusnier circles as $\tau\to0$. Their radii
tend to infinity, and the circles approach the
principal-normal line (assuming genericity assumptions such as $\kappa' \neq 0$).

\end{proof}

\begin{proposition}
\label{prop:osculating-sphere-sections}
Suppose that $\tau(t_0)\neq0$.
The circles having at least $X_{2,4}$ contact
with $\gamma$ at $\gamma(t_0)$ are precisely
the non-degenerate circular sections of the
osculating sphere by planes containing the
tangent line to $\gamma$ at $\gamma(t_0)$.
Furthermore, the Meusnier circle $M_{t_0}$
is the circle in the normal plane whose
diameter joins $\gamma(t_0)$ to the centre
of the osculating sphere. In particular, the radius of the Meusnier circle
is half that of the osculating sphere.

\end{proposition}

\begin{proof}
Take $t_0=0$. The centre of the osculating sphere
is given by (see, for example, \cite{BruGib})
\[
e(0)=\gamma(0)+\frac{1}{\kappa}N(0)
-\frac{\kappa'}{\tau\kappa^2}B(0).
\]
Let $C$ be a circle tangent to $\gamma$ at
$\gamma(0)$, with centre
\[
p=\gamma(0)+vN(0)+wB(0).
\]
Since $C$ passes through $\gamma(0)$, it is
a circular section of the osculating sphere
if and only if $p$ is the orthogonal
projection of $e(0)$ onto the plane of $C$.
As this plane is spanned by $T$ and
$p-\gamma(0)$, and $e(0)-p$ lies in the normal
plane, this condition is equivalent to
\[
\langle e(0)-p,p-\gamma(0)\rangle=0.
\]
Substituting the expressions for $e(0)$ and $p$
gives
\[
v^2+w^2-\frac{v}{\kappa}
+\frac{\kappa'}{\tau\kappa^2}w=0,
\]
which is precisely the equation of the
Meusnier circle obtained in Proposition \ref{prop:Meusnier-circle}.
This establishes the first assertion.

Moreover, the orthogonality condition
\[
\langle e(0)-p,p-\gamma(0)\rangle=0
\]
shows that the locus of such centres is
the circle in the normal plane with
diameter joining $\gamma(0)$ and $e(0)$.
\end{proof}

\begin{figure}[htbp]
\centering
\includegraphics[width=0.5\textwidth]{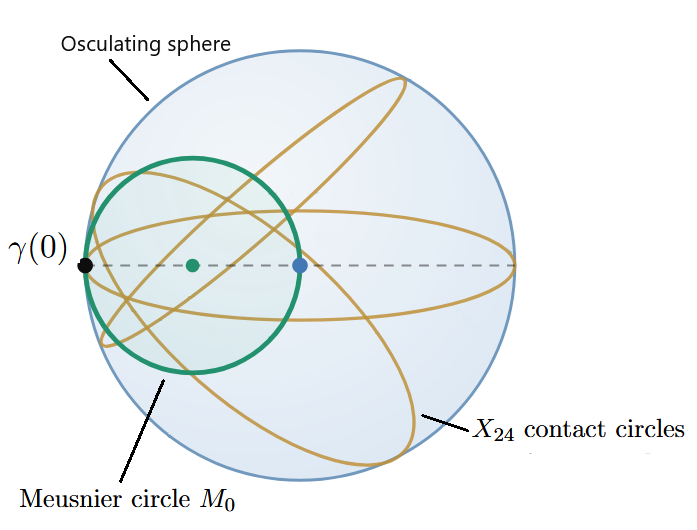}
\caption{The Meusnier circle $M_0$, some $X_{2,4}$ contact circles and the osculating sphere for $\gamma$ at $t=0$.}
\label{osc_sphere}
\end{figure}

In particular, the radius of the Meusnier circle
is half that of the osculating sphere.

Thus, the distinction between $X_{2,4}$ and
$X_{2,5}$ contact reflects the order of contact
of the osculating sphere with the space curve,
whilst the distinction between the $X_{2,j}$
and $X_{3,j}$ contact types reflects whether
or not the plane of the circle is the
osculating plane.

\subsection{The curve of Meusnier circle centres}
\label{sec_Meus_circ}
We now turn our attention to the centres of Meusnier
circles which, as the following proposition shows,
trace out a regular space curve. Note that these
centres are not centres of contact circles themselves
but are useful in parametrising the surface $\Sigma^M$.

\begin{proposition}\label{prop:regcir}
On an interval where $\tau\neq0$, the centres of
the Meusnier circles $M_t$ form a regular
space curve
\[
c(t)=
\gamma(t)
+\frac{1}{2\kappa(t)}N(t)
-\frac{\kappa'(t)}{2\tau(t)\kappa(t)^2}B(t).
\]
\end{proposition}

\begin{proof}
By Proposition \ref{prop:osculating-sphere-sections},
the centre of the Meusnier circle is the midpoint
of $\gamma(t)$ and the centre $e(t)$ of the
osculating sphere. Thus,
\[
c(t)=\frac12\big(\gamma(t)+e(t)\big).
\]
Writing $r=1/\kappa$, we have
\[
e(t)=\gamma+rN+\frac{r'}{\tau}B.
\]
Differentiating and using the Frenet--Serret
equations gives
\[
e'(t)=\sigma B,
\qquad
\sigma:=r\tau+
\left(\frac{r'}{\tau}\right)'.
\]
Consequently,
\[
c'(t)=\frac12(T+\sigma B).
\]
Since the coefficient of $T$ is $1/2$, we have
$c'(t)\neq0$, and therefore $c$ is regular.
\end{proof}

\begin{figure}[htbp]
\centering
\includegraphics[width=0.45\textwidth]{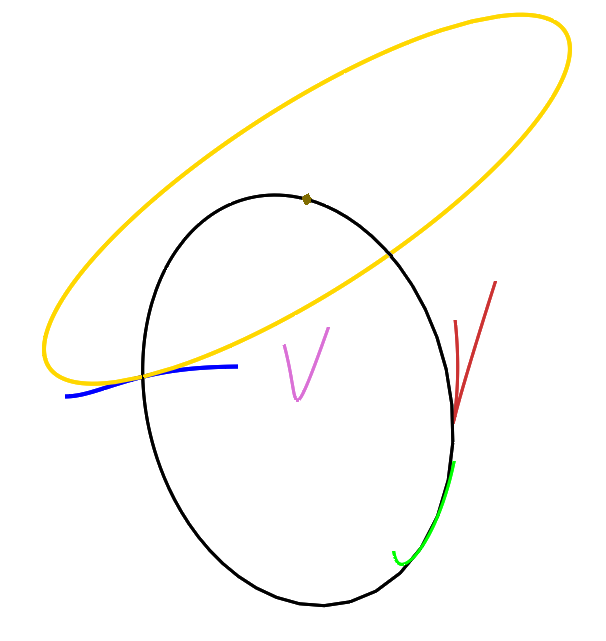}
\caption{Example of the geometry at a fixed point for a curve $\gamma(t)$ with $\sigma=0$ at $t=0$. The black curve is the Meusnier circle $M_0$, the gold curve is just one of the $X_{2,5}$ contact circles whose centre lies on $M_0$, the pink
curve is $c(t)$, 
the green curve is the osculating-circle centre branch, and the red curve is the curve of osculating-sphere centres (which has a cusp since $\sigma = 0$ in this example).}
\label{fig:grh2}
\end{figure}

\begin{remarks}
\label{sigma remarks}
\begin{enumerate}
\item
The invariant %$\sigma$ 
\[
\sigma=
\frac{
\kappa^2\tau^3-\kappa\kappa''\tau
+2{\kappa'}^2\tau+\kappa\kappa'\tau'
}
{\kappa^3\tau^2}.
\]
introduced in equation \ref{sigma-exp} to give the condition for $X_{2,5}$ contact (and $X_{3,5}$ on the
osculating-circle branch) is the same invariant that appears when considering contact between space curves and spheres.   
Since $e'(t)=\sigma B$, the condition $\sigma=0$
is also precisely the condition for the curve
of centres of osculating spheres $e(t)$ to be non-regular.
It is also the condition for the generic $A_3$
contact of the osculating sphere to become at
least $A_4$ (see for example \cite{forgotten,IFRT}).  The condition $\sigma' \neq 0$ guarantees exactly $A_4$, and this is the same as the non-vanishing of expression (\ref{eq:det35}).

\medskip

\item
If $\gamma(t)$ lies on a sphere with centre $e(t)=0$
and radius $R$, then
\[
c(t)=\frac12\big(\gamma(t)+0\big).
\]
Hence, $c$ is a homothetic copy of $\gamma$,
with centre of homothety $0$ and ratio $1/2$.
In particular, $c$ lies on the concentric
sphere of radius $R/2$.
\end{enumerate}
\end{remarks}

\section{The surface of $X_{2,4}$ circle centres $\Sigma^M$}
\label{Sigma}
We now  consider the surface $\Sigma^M$ which is the locus of the centres of circles making at least $X_{2,4}$ contact with $\gamma$.  
For a fixed point $\gamma(t)$ with $\tau(t)\neq0$, the centres of circles
making at least $X_{2,4}$ contact with the space curve form the Meusnier
circle $M_t$ in the normal plane. As $t$ varies, the union of these circles sweep
out a surface, which we denote by $\SigM$. 

\begin{remark}
    Circular surfaces are investigated in \cite{circularsurface} only in that paper the radii of the circles are fixed.  In that paper it is shown that the circular surfaces have two {\em striction curves} on which the singularities of the surface occur, and that these striction curves are diametrically opposite each other.   
\end{remark}

Our aim is to classify the singularities of the surface and relate them to the contact type between the circle and the space curve, and our main result is the following Theorem.

\begin{theorem}
   For a generic space curve, the local singularities of the Meusnier surface $\Sigma^M$ are diffeomorphic to a smooth surface, a cuspidal edge, a Whitney umbrella or a folded umbrella. The corresponding contact and geometric conditions are summarised in the following table:
\end{theorem}

\renewcommand{\arraystretch}{1.3}
\begin{table}[htbp]
\centering
%\caption{Contact types and corresponding singularities of the Meusnier surface $\Sigma^M$.}
\label{tab:Meusnier-classification}

\small
\setlength{\tabcolsep}{6pt}
\renewcommand{\arraystretch}{1.5}

\begin{tabular}{|
>{\centering\arraybackslash}p{0.13\textwidth}|
>{\centering\arraybackslash}p{0.29\textwidth}|
>{\centering\arraybackslash}p{0.18\textwidth}|
>{\centering\arraybackslash}p{0.25\textwidth}|}
\hline

\textbf{Condition} &
\textbf{Contact on the Meusnier circle} &
\textbf{Additional condition} &
\textbf{Surface type}\\
\hline

\multirow{3}{*}{$\sigma\neq0$}
&
General point: $X_{2,4}$
&
---
&
Smooth surface
\\
\cline{2-4}

&
\multirow{2}{*}{Osculating circle centre: $X_{3,4}$}
&
$E_1\neq0$
&
Cuspidal edge
\\
\cline{3-4}

&
&
$E_1=0$
&
Folded umbrella
\\
\hline

\multirow{3}{*}{$\sigma=0$}
&
\multirow{2}{*}{General point: $X_{2,5}$}
&
General point
&
Smooth surface
\\
\cline{3-4}

&
&
$p_{\rm opp}$
&
Whitney umbrella
\\
\cline{2-4}

&
Osculating circle centre: $X_{3,5}$
&
---
&
Cuspidal edge
\\
\hline

\multirow{2}{*}{$\tau=0$}
&
General point: $X_{2,4}$
&
---
&
Smooth surface
\\
\cline{2-4}

&
Osculating circle centre: $X_{3,4}$
&
Generic zero of torsion 
&
Cuspidal edge
\\
\hline

\end{tabular}

\caption{
A table showing the contact types and corresponding singularities
of the Meusnier surface $\Sigma^M$ for a generic curve $\gamma$. We denote by \(p_{\mathrm{opp}}\) the point on the Meusnier circle diametrically opposite $\gamma(t)$.}

\end{table}

The classification is obtained by first considering the conditions for when the surface fails to be regular (Proposition \ref{prop:singular-two-ways}), and then considering each singularity in turn by determining the image of the relevant map up to $\mathcal A$-equivalence  (Proposition \ref{prop:singular-two-ways}-\ref{prop:folded-umbrella}).

\medskip 

\noindent {\bf Parametrisation of the surface $\Sigma^M$}

For brevity, introduce  \[
\alpha=\frac{1}{2\kappa},
\qquad
\beta=\frac{\kappa'}{2\tau\kappa^2},
\]
so that, for $\tau\neq0$, 
we can write the centre of Meusnier circle
$M_t$ as
\[
c(t)=\gamma(t)+\alpha(t)N(t)-\beta(t)B(t),
\]
with radius
\[
R_M=\sqrt{\alpha^2+\beta^2}.
\]
Thus, introducing the variable $\theta$, the surface $\Sigma^M$ can be parametrised by
\begin{equation}
S(t,\theta)=c(t)+R_M(t)
\bigl(\cos\theta\,N(t)+\sin\theta\,B(t)\bigr)
\label{eq:circular-surface}
\end{equation}
and we have the following proposition.

\begin{proposition}
\label{prop:singular-two-ways}
Suppose that $\tau\neq0$. The surface $\Sigma^M$ is
regular except at the following points:
\begin{enumerate}
\item The centre of the osculating circle,
\[
p_{\mathrm{osc}}(t)
=\gamma(t)+\frac{1}{\kappa}N(t),
\]
which is always singular. The corresponding contact
is generically of type $X_{3,4}$, becoming $X_{3,5}$
when $\sigma=0$.

\item The point
\[
p_{\mathrm{opp}}(t)
=\gamma(t)+\frac{1}{\kappa}N(t)
-\frac{\kappa'}{\tau\kappa^2}B(t),
\]
which is singular when $\sigma=0$. When $\kappa'\neq0$,
this point is distinct from $p_{\mathrm{osc}}(t)$,
is diametrically opposite $\gamma(t)$ on the
Meusnier circle, and corresponds to $X_{2,5}$ contact.
\end{enumerate}
When $\kappa'=0$, the two points $p_{\mathrm{osc}}(t)$ and  $ p_{\mathrm{opp}}(t)$ coincide.
\end{proposition}

\begin{proof}
From Proposition~\ref{prop:regcir}, we have
\[
c'=\frac12T+\frac12\sigma B,
\qquad
\alpha'=-\tau\beta,
\qquad
\beta'=\tau\alpha-\frac12\sigma.
\]
Consequently,
\[
R_MR_M'
=\alpha\alpha'+\beta\beta'
=-\frac12\beta\sigma,
\]
so that
\begin{equation}
R_M'=-\frac{\beta\sigma}{2R_M}.
\label{eq:RM-prime}
\end{equation}

Differentiating \eqref{eq:circular-surface} and using
the Frenet-Serret formulae gives
\begin{align*}
S_t={}&
\left(\frac12-\kappa R_M\cos\theta\right)T\\
&+\left(R_M'\cos\theta-\tau R_M\sin\theta\right)N\\
&+\left(R_M'\sin\theta+\tau R_M\cos\theta
+\frac12\sigma\right)B,
\end{align*}
and
\[
S_\theta
=R_M(-\sin\theta\,N+\cos\theta\,B).
\]

Since $S_\theta\neq0$, the surface is singular
precisely when $S_t$ and $S_\theta$ are linearly
dependent. As $S_\theta$ has no $T$ component,
we must have
\begin{equation}
\cos\theta=\frac{1}{2\kappa R_M}
=\frac{\alpha}{R_M}.
\label{eq:cos-singular}
\end{equation}

Moreover, $S_\theta$ is perpendicular to $S-c$.
Hence the remaining condition is
\[
\langle S_t,S-c\rangle=0,
\]
which simplifies to
\begin{equation}
R_M'+\frac12\sigma\sin\theta=0.
\label{eq:second-singular}
\end{equation}

Since $R_M^2=\alpha^2+\beta^2$, equation
\eqref{eq:cos-singular} gives
\[
\sin\theta=\pm\frac{\beta}{R_M}.
\]
Using \eqref{eq:RM-prime}, the second condition
becomes
\[
-\frac{\beta\sigma}{2R_M}
+\frac12\sigma\sin\theta=0.
\]

For $\sin\theta=\beta/R_M$, this condition
is automatically satisfied, and
\[
S=\gamma+\alpha N-\beta B+\alpha N+\beta B
=\gamma+\frac1\kappa N.
\]
Thus $p_{\mathrm{osc}}(t)$ is always singular.

For $\sin\theta=-\beta/R_M$, the second
condition reduces to
\[
\beta\sigma=0.
\]
When $\beta\neq0$, this is equivalent to
$\sigma=0$, and the corresponding point is
\[
S=\gamma+2\alpha N-2\beta B
=\gamma+\frac1\kappa N
-\frac{\kappa'}{\tau\kappa^2}B.
\]
Since $p_{\mathrm{opp}}=2c-\gamma$, this point
is diametrically opposite $\gamma(t)$ on
the Meusnier circle.

Finally, when $\beta=0$ (i.e.
$\kappa'=0$) the two choices of $\sin\theta$
coincide and give
$p_{\mathrm{osc}}=p_{\mathrm{opp}}$.
\end{proof}

\begin{figure}[ht]
\begin{minipage}[b]{.47\textwidth}
\centering
\includegraphics[width=0.9\textwidth]{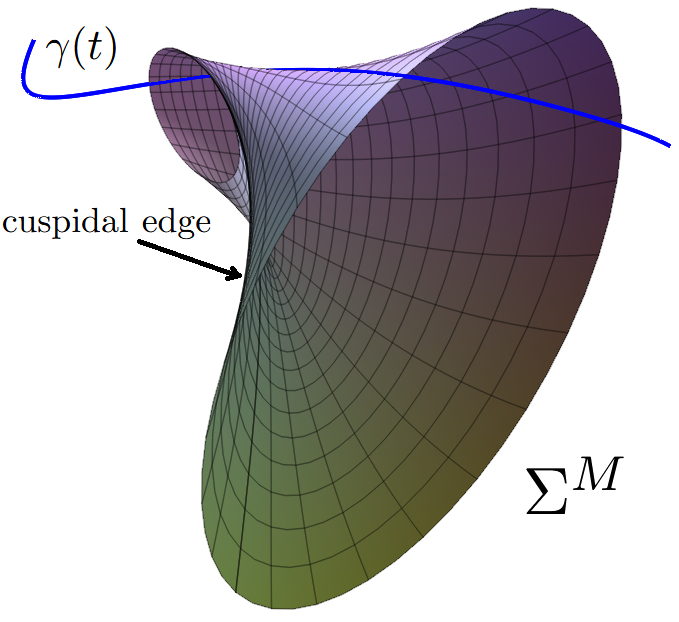}
\caption{An example of a general curve $\gamma$ (i.e. $\sigma \neq 0, \tau \neq 0$ etc.) and its surface $\Sigma^M$.  The cusp edge of $X_{3,4}$ points can be seen for points lying in the osculating plane to $\gamma$.  }
\label{smooth_surface}
\end{minipage}
\hfill
\begin{minipage}[b]{.47\textwidth}
\centering
\includegraphics[width=1\textwidth]{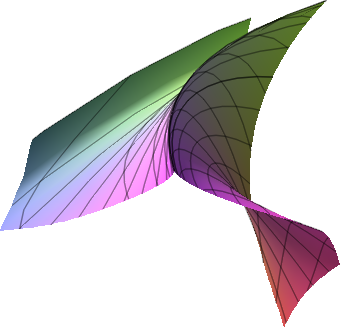}
\caption{Close up of the cuspidal edge in Figure \ref{smooth_surface}. \newline \phantom{} \newline \phantom{}}
\label{cusp edge}
\end{minipage}
\end{figure}

\subsection{The case $\tau=0$}

We now consider the surface at a zero of torsion.
At a generic such point $t=t_0$, we have
\[
\tau(t_0)=0,\qquad
%\tau'(t_0)\neq0,\qquad
\kappa'(t_0)\neq0.
\]
The parametrisation \eqref{eq:circular-surface}
is not defined at $\tau=0$, since the centre
and radius of the Meusnier circle contain
$1/\tau$. However, the circle itself has a
well-defined limiting form.

\begin{proposition}
\label{prop:tau-zero-smooth}

At a generic zero of torsion, the Meusnier surface $\Sigma^M$ extends smoothly across the principal-normal line. It is regular at every point of this line except the centre of the osculating circle, which belongs to the singular branch \(p_{\mathrm{osc}}\).
\end{proposition}

\begin{proof}
For $\tau\neq0$, the Meusnier circle in the
normal plane is given by
\[
\eta_2^2+\eta_3^2
-\frac{\eta_2}{\kappa}
+\frac{\kappa'}{\tau\kappa^2}\eta_3=0.
\]
Multiplying by $\tau\kappa^2$ gives
\begin{equation}
\tau\kappa^2(\eta_2^2+\eta_3^2)
-\tau\kappa\eta_2+\kappa'\eta_3=0.
\label{eq:Meusnier-implicit}
\end{equation}
This equation remains well defined at
$\tau=0$. Since $\kappa'(t_0)\neq0$,
it reduces to
\[
\eta_3=0,
\]
which is the principal-normal line.

Furthermore, the implicit function theorem
allows us to solve
\eqref{eq:Meusnier-implicit} locally for
$\eta_3=h(t,\eta_2)$, where $h$ is smooth
near any point of the limiting line.
In particular,
\[
h(t_0,\eta_2)=0.
\]

The surface can therefore be parametrised
locally by
\begin{equation}
S(t,s)=\gamma(t)+sN(t)+h(t,s)B(t).
\label{eq:tau-zero-surface}
\end{equation}

At $t=t_0$, we have
\[
S_s=N,
\]
since $h(t_0,s)=0$ and consequently
$h_s(t_0,s)=0$.

Differentiating with respect to $t$ gives
\[
S_t
=T+sN'+h_tB+hB'.
\]
Using the Frenet-Serret formulae
\[
N'=-\kappa T+\tau B,
\qquad
B'=-\tau N,
\]
and setting $\tau(t_0)=0$, we obtain
\[
S_t(t_0,s)
=(1-\kappa s)T+h_t(t_0,s)B.
\]

To determine $h_t$, differentiate
\eqref{eq:Meusnier-implicit} with respect
to $t$, keeping $s=\eta_2$ fixed.
At $t=t_0$, this gives
\[
\tau'\kappa^2s^2-\tau'\kappa s
+\kappa' h_t(t_0,s)=0,
\]
so
\[
h_t(t_0,s)
=-\frac{\tau'\kappa}{\kappa'}
s(\kappa s-1).
\]
Consequently,
\[
S_t(t_0,s)
=(1-\kappa s)
\left(T+\frac{\tau'\kappa}{\kappa'}sB\right),
\qquad
S_s(t_0,s)=N.
\]
Since the vector in brackets has a nonzero
$T$ component, the surface is regular
whenever $s\neq1/\kappa$.

At $s=1/\kappa$, however, $S_t=0$.
Thus the surface is singular at
\[
\gamma(t_0)+\frac1\kappa N(t_0),
\]
the centre of the osculating circle.
\end{proof}

\subsection{$X_{2,5}$ point}
To study a generic $X_{2,5}$ point, it is convenient to change the angular parametrisation so that the corresponding point is given by $\theta=0$. We therefore write the surface as 
\[ \begin{aligned} S_{\mathrm{opp}}(t,\theta) ={}& \gamma+\alpha N-\beta B\\ &+ (\alpha N-\beta B)\cos\theta + (\beta N+\alpha B)\sin\theta. \end{aligned} \] At $\theta=0$ this gives \[ S_{\mathrm{opp}}(t,0) = \gamma +2\alpha N-2\beta B, \] 
which is the point corresponding to the branch 
\[ \cos\theta=\frac{\alpha}{R_M}, \qquad \sin\theta=-\frac{\beta}{R_M} \] 
in the original parametrisation. In these adapted coordinates, this point is singular precisely when \[ \sigma=0, \] apart from the exceptional case $\beta=0$.

\begin{figure}[htbp]
\centering
\includegraphics[width=0.8\textwidth]{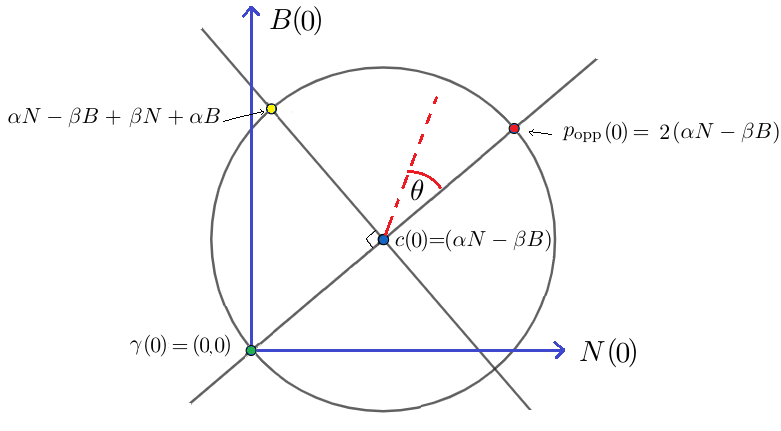}
\caption{The parametrisation of the surface near $p_{\mathrm{opp}}(0) = 2(\alpha N-\beta B)$.}
\label{fig:grh2}
\end{figure}

%By choosing the direction of the line joining the origin to the centre of the circle to be the `axis', and the radius of the circle in this direction being mulitplied by $\cos(\theta)$ and its anti-clockwise rotation multiplied by $\sin(\theta)$,  we can parametrise the same surface so that now the point of interest appears at  $t=\theta=0$.

%The singular point of the surface ... for a circle with $X_{25}$ contact lies on the opposite side of the circle to where it makes contact with $\gamma(t)$.  Instead of the parametrisation (\ref{surface-simple}), we prefer to use the parametrisation
%\[\gamma(t) + \gamma(t) + \frac{\gamma(t)}{|\gamma(t)|}\left(\gamma(t)\cos(\theta) + r^\perp(t)\sin(\theta)\right)\]  
%\[\gamma(t) + \gamma(t) + \left(\gamma(t)\cos(\theta) + r^\perp(t)\sin(\theta)\right)\]  

%where $\gamma(t)$ denote the `radius' vector from the curve $\gamma(t)$ to the centre of the circle $c(t)$ given by
%\[ \gamma(t) = \frac{1}{2\kappa}N(t) - \frac{\kappa'}{2\tau\kappa^2} B(t)\]
%and  $r^\perp(t)$ its anticlockwise rotation by $\pi/2$ given by
%\[ r^\perp(t) = \frac{\kappa'}{2\tau\kappa^2}N(t) + \frac{1}{2\kappa}B(t),\]
%as this means that the singular point of interest is parametrised locally near $s=\theta=0$.

%DOES THIS INTRODUCE A PROBLEM WHEN K' =0 ?

\begin{proposition}
Suppose that $\sigma=0$ and $\kappa'\neq0$.
Under the genericity assumptions, the surface
$\Sigma^M$ has a Whitney umbrella (cross-cap)
singularity at $p_{\mathrm{opp}}$ (the centre of the over-osculating sphere).
\label{WUX25prop}
\end{proposition}

\begin{proof}
The $1$-jet of the parametrisation of $S_{\mathrm{opp}}$ is
\[
j^1(X,Y,Z)=
\left(
0,\,
\frac1\kappa+\frac{\kappa'}{2\kappa^2\tau}\theta,\,
-\frac{\kappa'}{\tau\kappa^2}
+\frac{\kappa^2\tau^3-\kappa''\kappa\tau+2{\kappa'}^2\tau+\kappa'\tau'\kappa}
{\tau^2\kappa^3}t
+\frac{\theta}{2\kappa}
\right).
\]

Hence the parametrisation is regular provided
\[ \sigma = \frac{\kappa^2\tau^3-\kappa''\kappa\tau+2{\kappa'}^2\tau+\kappa'\tau'\kappa}
{\tau^2\kappa^3} \neq0
\]
and
\[
\kappa'\neq0.
\]

The first step is to translate the target by
\[
\left(0,-\frac1\kappa,  \frac{\kappa'}{\tau\kappa^2}  \right),
\]
and then apply the linear change of target coordinates

\begin{equation}
(X,Y,Z)\mapsto
\left(
X,\,
\frac{\kappa'}{2\tau\kappa^2}Y-\frac1{2\kappa}Z,\,
\frac1{2\kappa}Y+\frac{\kappa'}{2\tau\kappa^2}Z
\right).
\label{LT-Whitney}
\end{equation}

Suppose now that
\[
\kappa^2\tau^3-\kappa''\kappa\tau
+2\kappa'^2\tau+\kappa'\tau'\kappa=0.
\]
Then the rank of the differential drops to one, and the $1$-jet becomes
\[
(0,u,0),
\]
after a linear rescaling of the target.

The $2$-jet is
\begin{equation}
\label{uptoEucl}
\left(
-\frac{\kappa\kappa'}
{\tau\sqrt{\kappa^2+\kappa'^2/\tau^2}}\,uv,\,
u,\,
\frac{\kappa^2}
{\sqrt{\kappa^2+\kappa'^2/\tau^2}}\,u^2
+\Lambda v^2
\right),
\end{equation}
where
\[
\Lambda=
\kappa\kappa'\tau
\left(
2\kappa'\kappa\tau^3
+3\tau'\kappa^2\tau^2
+3\kappa''\kappa'\tau
+\tau''\kappa'\kappa
+3{\kappa'}^2\tau'
-\kappa\tau\kappa'''
\right).
\]

Since $\kappa\kappa'\tau\neq0$, the coefficient of
$uv$ is nonzero. Moreover, the condition
$\Lambda\neq0$ is precisely the non-degeneracy
condition for the generic $X_{2,5}$ contact.
Thus, after removing the $u^2$ term by a target
coordinate change and rescaling the coordinates,
the $2$-jet is reduced to
\[
(u,uv,v^2),
\]
which is 2-determined and is the standard normal form of the Whitney
umbrella (cross-cap).

\end{proof}

\begin{figure}[ht]
\begin{minipage}[b]{.45\textwidth}
\centering
\includegraphics[width=0.8\textwidth]{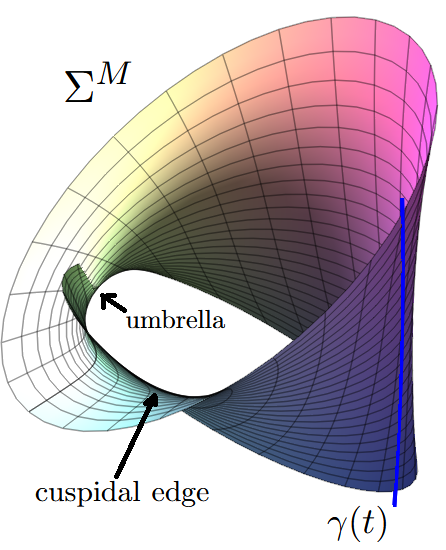}
\caption{Example of the $\Sigma^M$ surface when $\sigma=0$.   The cuspidal edge and a Whitney umbrella can be seen. }
\label{sigma=0}
\end{minipage}
\hfill
\begin{minipage}[b]{.5\textwidth}
\centering
\includegraphics[width=1.1\textwidth]{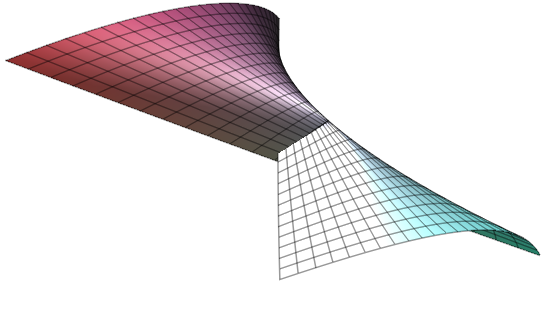}
\caption{Close up of the Whitney umbrella at an $X_{2,5}$ from Figure \ref{sigma=0}.\newline}
\label{umbrella}
\end{minipage}
\end{figure}

\begin{remark}
Although our main interest is in classifying the surface
$\Sigma^M$ up to diffeomorphism, the initial set up, and the above reduction to the
2-jet (\ref{uptoEucl}) is essentially Euclidean (apart from a
rescaling of the $X$ coordinate in (\ref{LT-Whitney})).
This allows us to distinguish between elliptic and
hyperbolic cross-caps in the sense of
\cite{OsetSinhaSaji}. Since
\[
\frac{\kappa^2}
{\sqrt{\kappa^2+\kappa'^2/\tau^2}}>0,
\]
the sign of $\Lambda$ determines which case occurs, with
the cross-cap being elliptic when $\Lambda>0$ and
hyperbolic when $\Lambda<0$.
When $\Lambda=0$, the quadratic form becomes
degenerate, corresponding to the transition between
these two cases. Moreover, under the assumption
$\kappa\kappa'\tau\neq0$, the condition $\Lambda\neq0$
is precisely the nondegeneracy condition for
$X_{2,5}$ contact.
\end{remark}

\subsection{Osculating plane and the $X_{3,4}$ strata}
\label{sec_X34}
Similarly, to study the singular $X_{3,4}$ strata lying in the osculating plane, we use the parametrisation \[ \begin{aligned} S_{\mathrm{osc}}(t,\theta) ={}& \gamma+\alpha N-\beta B\\ &+ (\alpha N+\beta B)\cos\theta + (\beta N-\alpha B)\sin\theta. \end{aligned} \] which is local to $p_{\mathrm{osc}}(0)$, since \[ S_{\mathrm{osc}}(t,0) = \gamma+2\alpha N = \gamma+\frac{1}{\kappa}N. \] Thus this parametrisation places the osculating-plane singular point at the origin of the angular coordinate.

We now consider the singularities of the Meusnier surface
$\Sigma^M$ corresponding to circles lying in the osculating
plane, with either $X_{3,4}$ or $X_{3,5}$ contact.

The nondegeneracy condition arising in the classification
is expressed in terms of
\begin{eqnarray}
\label{exp_E1}
E_1 &=&
2\tau^5\kappa^3
-4\kappa''\tau^3\kappa^2
-4{\kappa'}^2\kappa^3\tau
+6\kappa'^2\kappa\kappa^2\tau
+7{\kappa'}^2\kappa\tau^3
-{\kappa'}^2\kappa^3\tau
-{\kappa'}^2\kappa\tau^3
\nonumber\\
&&
+2\kappa'\tau'\kappa^2\tau^2
+3\kappa'\tau'\kappa^2\tau^2
+2\kappa''^2\kappa\tau
-\kappa''\kappa'^2\tau
-2\kappa''\kappa'\tau'\kappa
+\tau''\kappa'^2\kappa
\nonumber\\
&&
+3\kappa'^3\tau'
-\kappa'\kappa\tau\kappa'''.
\end{eqnarray}

We first consider the case $\tau\neq0$, for which
the parametrisation $S_{\mathrm{osc}}(t,\theta)$
is defined.

\begin{proposition}
\label{prop:X34-cusp}
Suppose that $\tau(t_0)\neq0$.
The Meusnier surface $\Sigma^M$ corresponding
to circles lying in the osculating plane with
either $X_{3,4}$ or $X_{3,5}$ contact has
a cuspidal edge, provided $E_1\neq0$.
\end{proposition}

\begin{proof}
Take $t_0=0$.

The 1-jet of the parametrisation
$S_{\mathrm{osc}}(t,\theta)$ is given by
\[
\left(
0,
\frac{1}{\kappa}
+\frac{\kappa'\theta}{2\kappa^2\tau}
-\frac{\kappa'}{\kappa^2}t,
-\frac{\theta}{2\kappa}
+\frac{\tau}{\kappa}t
\right),
\]
for which the Jacobian matrix has rank one.

Translating the target by
$\left(0,-\frac{1}{\kappa},0\right)$
and then applying the linear change of
target coordinates (\ref{LT-Whitney}),
as used in the proof of Proposition
\ref{WUX25prop}, reduces the 1-jet to
\[
\left(
0,
\frac{\kappa^2\tau^2+\kappa'^2}
{4\tau^2\kappa^4}\theta
-\frac{\kappa^2\tau^2+\kappa'^2}
{2\kappa^4\tau}t,
0
\right).
\]

Solving the second coordinate as a power
series for $\theta$ in terms of the new
coordinates, and renaming $t=v$, gives
the 2-jet
\begin{equation}
\label{2jetX34}
\left(
Auv+Bv^2,\,
u,\,
Cu^2+Duv+Ev^2
\right),
\end{equation}
where
\[
A=-\frac{2\kappa^3\kappa'\tau}
{\kappa^2\tau^2+\kappa'^2},
\qquad
B=-\frac{\kappa'}{2\kappa},
\]
\[
C=-\frac{2\kappa^4\tau^2}
{\kappa^2\tau^2+\kappa'^2},
\qquad
D=
\frac{
-\kappa^2\tau^3+\kappa''\kappa\tau
-2\kappa'^2\tau-\kappa'\tau'\kappa
}{
\kappa^2\tau^2+\kappa'^2
},
\]
and
\[
E=
\frac{
-\kappa^2\tau^3+\kappa''\kappa\tau
-2\kappa'^2\tau-\kappa'\tau'\kappa
}{
4\kappa^4\tau
}.
\]

We distinguish two cases.

\medskip
\noindent
\textit{Case 1: $\kappa'\neq0$.}

The quadratic parts involving $v$ are
linearly dependent modulo $u^2$,
since $AE-BD=0$.
Thus, up to $\mathcal A$-equivalence,
the quadratic terms in the third component
can be removed by subtracting a suitable
multiple of the first coordinate and
of the square of the second component.

Completing the square in $v$ by making
the change of variable
\[
v=v_1-\frac{A}{2B}u
\]
yields
\[
\left(
-\frac{\kappa'}{2\kappa}v_1^2,\,
u,\,
\frac{
-\kappa^2\tau^3+\kappa''\kappa\tau
-2\kappa'^2\tau-\kappa'\tau'\kappa
}{
4\kappa^4\tau
}v_1^2
\right).
\]

Since $\kappa'\neq0$, we can add a suitable
multiple of the first component to the third
to remove its quadratic terms.

Writing the first component to third order as
\[
a_{02}v_1^2+a_{30}u^3+a_{21}u^2v_1
+a_{12}uv_1^2+a_{03}v_1^3,
\]
where the $a_{ij}$ are expressions in the
curvature, torsion and their derivatives,
we make the source coordinate change
\[
v_1=v_2-\frac{a_{03}}{2a_{02}}v_2^2
-\frac{a_{12}}{2a_{02}}uv_2
-\frac{a_{21}}{2a_{02}}u^2.
\]

This removes the cubic terms involving $v_2$.
The remaining term in $u^3$ can be removed
by a target coordinate change.
Thus, up to $\mathcal A$-equivalence,
the first component reduces to
$a_{02}v_2^2$ to third order.
The resulting 3-jet has the form
\begin{equation}
\label{prenorm_E1}
\left(
A_1v^2,\,
u,\,
B_1u^3+C_1uv^2+E_1v^3
\right).
\end{equation}

Note that the term $u^2v$ is absent,
and the terms $u^3$ and $uv^2$ can be
removed using multiples of the first
two coordinates.

Hence, when $E_1\neq0$, the 3-jet
can be reduced to
\[
j^3f\sim(v^2,u,v^3),
\]
which is the 3-jet of the normal form of a cuspidal edge.

\medskip
\noindent
\textit{Case 2: $\kappa'=0$.}

In this case, both $A$ and $B$ vanish
in (\ref{2jetX34}).

Completing the square in $v$ in the
third component, and subtracting a
suitable multiple of the square of
the second component, reduces the
2-jet to
\[
(0,u,v^2).
\]

Proceeding to the 3-jet, a further
change of source coordinates and
removal of terms involving $u$ by
target coordinate changes gives,
up to $\mathcal A$-equivalence,
\[
j^3f\sim(v^3,u,v^2).
\]

Thus, in both cases, the $3$-jet can be reduced,
up to a permutation of the target coordinates,
to $(u,v^2,v^3)$.

We now show that the reduction can be made exact.
By the Morse lemma with parameters, we may
reduce the first two components of the map to
give
\[
f(u,v)=(u,v^2,h(u,v)).
\]

The singular locus of this map is given by
\[
v=0,\qquad h_v(u,v)=0.
\]
However, by Proposition \ref{prop:singular-two-ways}, the singular locus
contains a regular curve corresponding to the
centres of the osculating circles.
Since the singular locus is preserved under
source and target diffeomorphisms, and since
this curve is necessarily contained in the
line $v=0$, it must locally coincide with
this line. Hence
\[
h_v(u,0)\equiv0.
\]
In particular, all the coefficients of terms
of the form $u^iv$ in the Taylor expansion
of $h$ vanish.

After removing $h(u,0)$ by a target coordinate
change, we have
\[
h(u,0)\equiv0,\qquad h_v(u,0)\equiv0.
\]
Hence, by applying Hadamard's lemma twice,
we can write
\[
h(u,v)=v^2g(u,v),
\]
where $g$ is a smooth function.

Writing $g$ as the sum of its even and odd
parts in $v$, we obtain
\[
h(u,v)=v^2g_1(u,v^2)+v^3g_2(u,v^2),
\]
where $g_1$ and $g_2$ are smooth functions.
The first term can be removed by the target
coordinate change
\[
(X,Y,Z)\mapsto(X,Y,Z-Yg_1(X,Y)).
\]
Thus, the map is $\mathcal{A}$-equivalent to
\begin{equation}
\label{eq:osc-normal-form}
(u,v^2,v^3g_2(u,v^2)).
\end{equation}

Since the coefficient of $v^3$ is nonzero, we
have $g_2(0,0)\neq0$. The target coordinate change
\[
(X,Y,Z)\mapsto(X,Y,Zg_2(X,Y))
\]
is therefore a local diffeomorphism taking
$(u,v^2,v^3)$ to $(u,v^2,v^3g_2(u,v^2))$.
Hence the map is $\mathcal{A}$-equivalent to
the normal form of the cuspidal edge.
%Thus the surface also has an ordinary cuspidal edge in this case.
\end{proof}

We now consider the case $\tau=0$.
The parametrisation $S_{\mathrm{osc}}(t,\theta)$
used above is not defined at a zero of
torsion, so we instead use the local
parametrisation introduced in Proposition
\ref{prop:tau-zero-smooth}.

\begin{proposition}
\label{prop:tau-zero-cusp}
Suppose now that $\tau=0$.
The Meusnier surface $\Sigma^M$ corresponding
to circles lying in the osculating plane with
$X_{3,4}$ contact has a cuspidal edge,
provided $E_1\neq0$.
\end{proposition}

\begin{proof}
We use the local parametrisation
(\ref{eq:tau-zero-surface}) for the
surface $\Sigma^M$, introduced in
Proposition \ref{prop:tau-zero-smooth}:
\[
S(t,s)=\gamma(t)+sN(t)+h(t,s)B(t),
\]
where
\[
\tau\kappa^2(s^2+h^2)
-\tau\kappa s+\kappa'h=0.
\]
By genericity, we may assume that $\kappa'\neq0$.

The centre of the osculating circle
corresponds to $(t,s)=(0,1/\kappa)$.
At this point,
\[
S_t=0,\qquad S_s=N,
\]
so the map has corank one, with the kernel
of its differential spanned by $(1,0)$.

Differentiating the implicit equation
for $h$ with respect to $t$, keeping $s$
fixed, gives at $(0,1/\kappa)$
\[
h_t=0,\qquad
h_{tt}=-\frac{2\tau'}{\kappa},
\]
and
\[
h_{ttt}
=-\frac{3\tau''}{\kappa}
+\frac{3\kappa''\tau'}{\kappa\kappa'}
-\frac{6\kappa'\tau'}{\kappa^2}.
\]

Using the Frenet--Serret formulae,
we obtain
\[
S_{tt}
=-\frac{\kappa'}{\kappa}T
-\frac{\tau'}{\kappa}B
\]
and
\[
\begin{aligned}
S_{ttt}
={}&-\frac{\kappa''}{\kappa}T
-2\kappa'N\\
&+\left(
-\frac{2\tau''}{\kappa}
+\frac{3\kappa''\tau'}{\kappa\kappa'}
-\frac{6\kappa'\tau'}{\kappa^2}
\right)B.
\end{aligned}
\]

Choose target coordinates $(X,Y,Z)$
in the directions $(T,N,B)$, centred
at the osculating-circle centre.
Since $\kappa'\neq0$, we have
$X_{tt}\neq0$. Furthermore, the target
coordinate change
\[
Z_1=Z-\frac{\tau'}{\kappa'}X
\]
gives $(Z_1)_{tt}=0$ and
\[
\begin{aligned}
(Z_1)_{ttt}
&=
-\frac{2\tau''}{\kappa}
+\frac{4\kappa''\tau'}{\kappa\kappa'}
-\frac{6\kappa'\tau'}{\kappa^2}\\
&=
-\frac{2}{\kappa^2\kappa'}
\left(
\kappa\kappa'\tau''
-2\kappa\kappa''\tau'
+3\kappa'^2\tau'
\right).
\end{aligned}
\]

The singular locus is given by
\[
s=\frac{1}{\kappa(t)},
\]
and along this locus we have $S_t=0$.
Since $\kappa'\neq0$, the singular locus
is transverse to the null direction.

Differentiating the identity
\[
S_t\left(t,\frac{1}{\kappa(t)}\right)=0
\]
with respect to $t$ gives
\[
S_{tt}-\frac{\kappa'}{\kappa^2}S_{ts}=0.
\]
It follows that $(Z_1)_{ts}=0$ at
$(0,1/\kappa)$.   Moreover, since $h(0,s)\equiv0$, we have
$(Z_1)_{ss}=0$.
Thus the entire quadratic jet of $Z_1$ vanishes.

We may therefore choose source coordinates
$(u,v)$, with $u=Y$, such that the singular
locus is $v=0$ and the null direction at
the origin is $(0,1)$.

Since $X_{tt}\neq0$, proceeding as in
the proof of Proposition 4.6, we obtain
a map-germ of the form
\[
(u,v^2,v^3g_2(u,v^2)).
\]
Since $(Z_1)_{tt}=(Z_1)_{ts}=0$,
the condition $g_2(0,0)\neq0$ is equivalent
to $(Z_1)_{ttt}\neq0$.

When $\tau=0$, the condition $E_1\neq0$
is equivalent to
\[
\kappa\kappa'\tau''
-2\kappa\kappa''\tau'
+3\kappa'^2\tau'\neq0.
\]
Hence $g_2(0,0)\neq0$, and the map-germ
is $\mathcal A$-equivalent to
\[
(u,v^2,v^3),
\]
the normal form of a cuspidal edge.
\end{proof}

Provided $E_1\neq0$, the surface at an
$X_{3,4}$ point has a cuspidal edge.
When $\tau\neq0$, neither $\sigma=0$ nor
$\kappa'=0$, on its own, changes the
$\mathcal{A}$-equivalence class, and the
simultaneous occurrence of these conditions
does not occur generically. When $\tau=0$ and
$\kappa'\neq0$, the same condition $E_1\neq0$
ensures that the singularity is a cuspidal
edge, as established above.

Although these conditions do not change the
generic singularity type, they affect the
geometry of the cuspidal edge, as described
in the following proposition.

\begin{proposition}
\label{prop:cusp-geometry}
At a generic $X_{3,4}$ point, the cuspidal
edge of the Meusnier surface $\Sigma^M$
is tangent to the normal plane $\Pi_N$
of $\gamma$ at $\gamma(t_0)$.

Moreover:
\begin{enumerate}
\item If $\kappa'(t_0)=0$ and $\tau(t_0)\neq0$,
the cuspidal edge is tangent to the binormal
direction $B(t_0)$ and has at least
three-point contact with $\Pi_N$.

\item If $\tau(t_0)=0$ and $\kappa'(t_0)\neq0$,
the cuspidal edge is tangent to the
principal-normal direction $N(t_0)$,
and hence to the limiting Meusnier line.
\end{enumerate}
\end{proposition}

\begin{proof}
The cuspidal edge is parametrised by the
centres of the osculating circles,
\[
p_{\mathrm{osc}}(t)
=\gamma(t)+\frac{1}{\kappa(t)}N(t).
\]
Differentiating and using the Frenet--Serret
formulae gives
\[
p_{\mathrm{osc}}'
=-\frac{\kappa'}{\kappa^2}N
+\frac{\tau}{\kappa}B.
\]
Since this derivative has no $T$ component,
the cuspidal edge is tangent to the normal
plane $\Pi_N$ whenever the derivative is
nonzero.

If $\kappa'=0$ and $\tau\neq0$, its tangent
is parallel to $B$. If $\tau=0$ and
$\kappa'\neq0$, its tangent is parallel to
$N$, which is also the direction of the
limiting Meusnier line.

To determine the order of contact with
$\Pi_N$, differentiate again:
\[
\begin{aligned}
p_{\mathrm{osc}}''
={}&\frac{\kappa'}{\kappa}T\\
&+\frac{-\kappa\kappa''+2(\kappa')^2
-\kappa^2\tau^2}{\kappa^3}N\\
&+\frac{\kappa\tau'-2\kappa'\tau}
{\kappa^2}B.
\end{aligned}
\]
Thus
\[
\langle p_{\mathrm{osc}}''(t_0),T(t_0)\rangle
=\frac{\kappa'(t_0)}{\kappa(t_0)}.
\]
Consequently, the cuspidal edge has
at least three-point contact with
$\Pi_N$ precisely when $\kappa'(t_0)=0$.

At such a point, differentiating once
more gives
\[
\langle p_{\mathrm{osc}}'''(t_0),
T(t_0)\rangle
=
\frac{2\kappa''}{\kappa}+\tau^2.
\]
Hence the contact is exactly three-point
when
\[
2\kappa''+\kappa\tau^2\neq0,
\]
and is of higher order when this
expression vanishes.
\end{proof}

\begin{remark}
The condition $\kappa'=0$ corresponds to
a vertex of the projection of $\gamma$
onto its osculating plane. The additional
condition
\[
2\kappa'' + \kappa\tau^2=0
\]
gives higher-order contact of the
osculating-circle centre curve with the
normal plane. Unlike the vertex condition,
this also depends on the torsion of
$\gamma$. When $\tau=0$, the condition
reduces to $\kappa''=0$, corresponding,
together with $\kappa'=0$, to a
degenerate vertex of the projected curve.  In fact, if we regard a plane curve as a space curve in 3-space (for us a non-generic situation!) the $X_{3,4}$ locus, i.e. the cusp edge of $\Sigma$ coincides with the evolute of the plane curve. 
\end{remark}

The following example is of a curve with $\tau=0$.

\begin{figure}[htbp]
\centering
\includegraphics[width=0.4\textwidth]{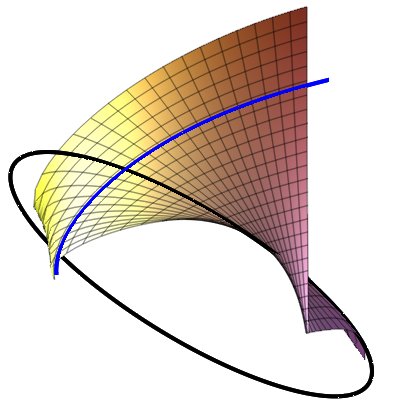}
\caption{Example \ref{tau0-EXa} of the Meusnier surface $\Sigma^M$ for a curve with $\tau=0$. The curve $\gamma$ (in blue) and one of the Meusnier circles, $M_{0.1}$ (black) is also shown.}
\label{tauzero_centres_fig}
\end{figure}

\begin{Example}
\label{tau0-EXa}
The space curve
\begin{equation*}
\gamma(t)=\left(t - \frac{1}{6}t^3 - \frac{1}{8}t^4 - \frac{1}{60}t^5 + \frac{1}{72}t^6, \frac{1}{2}t^2 + \frac{1}{6}t^3 - \frac{1}{24}t^4 - \frac{1}{20}t^5 - \frac{17}{720}t^6, \frac{1}{24}t^4 + \frac{1}{40}t^5 - \frac{1}{720}t^6
\right).
\end{equation*}
is an example of a curve with $\tau=0$ (and $\kappa=1$, $\kappa'=1, \tau'=1$) at $t=0$ and its Meusnier surface is illustrated in Figure~\ref{tauzero_centres_fig}.   The Meusnier surface is smooth at the origin and has a cuspidal edge corresponding to the osculating circle centre, and the direction of the tangent line to the cusp edge is tangent to the principal normal direction $N$ of $\gamma(0)$.
\end{Example}

The remaining case that needs to be considered in order to complete our classification is that of an $X_{3,4}$ point for which the new invariant $E_1$ vanishes, and to determine what happens along the cuspidal edge of $X_{3,4}$ centres on $\Sigma^M$ at such a point.

\begin{proposition}
\label{prop:folded-umbrella}
At an $X_{3,4}$ point satisfying $E_1=0$, and
under the generic nondegeneracy condition below,
the surface $\Sigma^M$ has a folded umbrella
(cuspidal crosscap) singularity.
\end{proposition}

\begin{proof}
Continuing from (18), suppose that $E_1=0$.
Since the $u^2v$ term vanishes identically, the remaining
cubic terms can be removed by suitable target
coordinate changes. After further source
coordinate changes and rescaling, the $4$-jet takes the form
\[
j^4f\sim
\left(
u,v^2,
a_{40}u^4+a_{22}u^2v^2
+a_{13}uv^3+a_{04}v^4
\right),
\]
where the coefficients $a_{ij}$ depend on the
curvature, torsion and their derivatives.
Note that $a_{31}=0$, by the argument given
in the proof of Proposition \ref{prop:X34-cusp}.

The terms involving only $u$ and $v^2$ can
be removed by target coordinate changes.
However the coefficient
\begin{eqnarray*}
    a_{13} &=& -\frac{1}{6 {\kappa'} \kappa  \left(\kappa^{2} \tau^{2}+{\kappa'}^{2}\right)}(-3 {\kappa'} \kappa^{5} \tau^{3}+5 {\kappa'} \kappa^{3} \tau^{5}+9 {\tau'} \kappa^{4} \tau^{4}+{\kappa''} {\kappa'} \kappa^{4} \tau +9 {\kappa''} {\kappa'} \kappa^{2} \tau^{3}-9 {\kappa''} {\tau'} \kappa^{3} \tau^{2} \\ && +7 {\tau''} {\kappa'} \kappa^{3} \tau^{2}+6 {\kappa'}^{3} \kappa^{3} \tau +4 {\kappa'}^{3} \kappa \tau^{3}-{\kappa'}^{2} {\tau'} \kappa^{4}+27 {\kappa'}^{2} {\tau'} \kappa^{2} \tau^{2}+3 {\kappa'} {\tau'}^{2} \kappa^{3}  -3 \kappa^{3} \tau^{3} {\kappa'''}  +{\tau'''} {\kappa'}^{2} \kappa^{2} \tau \\ && -9 {\kappa''}^{2} {\kappa'} \kappa  \tau -3 {\kappa''} {\tau''} {\kappa'} \kappa^{2}+12 {\kappa'}^{3} \tau  {\kappa''} -3 {\kappa''} {\kappa'}^{2} {\tau'} \kappa +3 {\kappa''} \kappa^{2} \tau  {\kappa'''} +8 {\tau''} {\kappa'}^{3} \kappa +12 {\kappa'}^{4} {\tau'})
\end{eqnarray*}
is generically nonzero (note $\tau'''$ appears in this expression multiplied by a generically nonzero coefficient, and $E_1$ is does not depend on $\tau'''$).  Therefore, the coefficient of $uv^3$ is non-vanishing and this term cannot be removed by changes in the target.

As shown in the proof of Proposition 4.6,
the existence of the singular branch given by
the centres of the osculating circles forces
all the coefficients $a_{i1}$ to vanish
identically. Furthermore, the map is
$\mathcal{A}$-equivalent to the form
(\ref{eq:osc-normal-form}), namely
\[
(u,v^2,v^3g_2(u,v^2)).
\]
Since $E_1=0$ and $a_{13}\neq0$, we have
\[
g_2(0,0)=0,\qquad
\frac{\partial g_2}{\partial u}(0,0)\neq0.
\]
Hence, applying the target coordinate change
\[
(X,Y,Z)\mapsto(g_2(X,Y),Y,Z)
\]
and taking new source coordinates
\[
(\tilde{u},\tilde{v})=(g_2(u,v^2),v),
\]
we obtain the normal form
\[
(\tilde{u},\tilde{v}^2,
\tilde{u}\tilde{v}^3),
\]
which is the folded umbrella.
\end{proof}

\begin{figure}[htbp]
\centering
\includegraphics[width=0.4\textwidth]{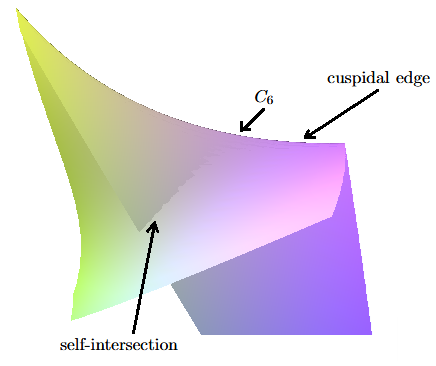}
\caption{A close-up of the folded umbrella in Example \ref{C6-EXa}. }
\label{C6_centres_fig}
\end{figure}

\begin{Example}
\label{C6-EXa}
The space curve
\begin{equation*}
\gamma(t)=\bigg(
 t-\frac32t^3-\frac34t^4
  +\frac{67}{40}t^5+\frac{311}{144}t^6,
 \frac32t^2+\frac13t^3-\frac{37}{12}t^4
  -\frac{337}{120}t^5+\frac{255317}{720}t^6,
 2t^3+\frac76t^4-\frac{404}{3}t^5
  -\frac{6695}{108}t^6
\bigg).
\end{equation*}
is an example of a curve with $E_1=0$ at $t=0$ and the corresponding folded umbrella singularity of its Meusnier surface is illustrated in Figure~\ref{C6_centres_fig}.
\end{Example}

\section{Conclusion}
We started by classifying the contact between a space curve and circles through the singularities of the associated contact map. We then studied the singularities of the Meusnier surface $\Sigma^M$, formed by the centres of circles making at least $X_{2,4}$ contact with the curve. This surface can be regarded as an analogue of the evolute of a plane curve, which is the locus of centres of circles making at least $A_2$ contact, with higher-order contact corresponding to singular points of the evolute.  

The classification of contact types also
reveals a close relationship between contact
with circles and contact with spheres.
When $\tau\neq0$, the circles having at least
$X_{2,4}$ contact are precisely the non-degenerate
circular sections of the osculating sphere by
planes containing the tangent line to the curve.
Their centres lie on the Meusnier circle,
whose diameter joins the point on the space
curve to the centre of its osculating sphere.  The centres of the
Meusnier circles themselves trace out a
regular space curve, even at points where
the curve of osculating sphere centres is
singular.
Thus, although our initial construction is
based on contact with circles, the resulting
surface is closely related to the focal curve
of the space curve.

The relationship between contact type and surface singularity of the Meusnier surface $\SigM$ is more complicated than the place curve analogue. In particular, the contact type alone does not completely determine the local diffeomorphism type of the surface. The folded umbrella singularity arises when the additional invariant $E_1$ vanishes, a condition which does not appear to be determined by the contact classification. Conversely, $X_{3,5}$ contact does not produce a different local diffeomorphism type from $X_{3,4}$ contact, at least under the genericity assumptions considered here.

The geometry of the Meusnier surface  reflects both the contact of the curve with spheres and with planes. In particular, the conditions $\sigma=0$ and $\tau=0$ both play a role in the classification. The condition $\kappa'=0$ is also of interest. Although it does not change the local diffeomorphism type of the Meusnier surface, it corresponds to a vertex of the projection of the curve onto its osculating plane.

\end{document}